\documentclass{amsart}

\usepackage[foot]{amsaddr}

\usepackage[T1]{fontenc}
\usepackage[utf8]{inputenc}
\usepackage[USenglish]{babel}
\usepackage{textcase}

\usepackage[
	bookmarks=true,
	plainpages=false,
	linktocpage,
	colorlinks=true,
	citecolor=green!80!black,
	linkcolor=red!70!black,
	filecolor=magenta,
	urlcolor=magenta,
	breaklinks,
	pdfauthor={Martin Winter},
]{hyperref}

\usepackage{amsmath,amsthm}
\usepackage{calc}               
\usepackage{mathtools}          

\iftrue
    \usepackage{amssymb}        
\else
    \usepackage[charter,cal=cmcal]{mathdesign}
\fi

\usepackage[foot]{amsaddr}

\usepackage{colortbl,color}     
\usepackage[dvipsnames]{xcolor}
\usepackage{centernot}          
\usepackage{array}              
\usepackage{enumitem,moreenum}  
\usepackage{cite}               
\usepackage[nameinlink,capitalize,noabbrev]{cleveref}

\usepackage{nicefrac}

\usepackage[font=small,labelfont=bf]{caption}

\usepackage{blkarray}

\usepackage{inconsolata}        
\usepackage{dsfont}

\newcommand{\RR}{\mathbb{R}}    

\newcommand{\Tsymb}{\top}
\newcommand{\T}{^{\Tsymb}}

\let\:=\colon
\let\<=\langle
\let\>=\rangle
\let\x=\times

\newcommand{\nls}{\nolinebreak\space}

\newcommand{\freespace}{\kern.07em}

\newcommand{\bs}[1]{\boldsymbol{#1}}

\newcommand{\barbs}[1]{\bar{\boldsymbol{#1}}}
\newcommand{\tilbs}[1]{\tilde{\boldsymbol{{#1}}}}

\definecolor{NiceBlue}{rgb}{0.15, 0.2, 0.75}
\colorlet{HighlightColor}{NiceBlue!90}
\newcommand{\Def}[1]{\textcolor{HighlightColor}{\textit{#1}}}

\newcommand{\labelstyle}[1]{\upshape(\textit{#1})}
\newcommand{\mylabel}{\labelstyle{\roman*}}
\newenvironment{myenumerate}{\begin{enumerate}[label=\mylabel]}{\end{enumerate}}
\def\itm#1{{\labelstyle{\romannumeral#1\relax}}}

\newcommand{\saysstyle}{\footnotesize}
\newcommand{\msaysletter}{M}
\newcommand{\msayscolor}{RubineRed}
\newcommand{\msays}[1]{{\saysstyle\textcolor{\msayscolor}{\textbf{\msaysletter:} #1}}}

\theoremstyle{plain}  
\newtheorem{theorem}{Theorem}[section]

\newtheorem{lemma}[theorem]{Lemma}
\newtheorem{proposition}[theorem]{Proposition}

\theoremstyle{definition}

\crefname{theorem}{Theorem}{Theorems}
\crefname{proposition}{Proposition}{Propositions}
\crefname{lemma}{Lemma}{Lemmas}
\crefname{corollary}{Corollary}{Corollaries}
\crefname{conjecture}{Conjecture}{Conjecture}
\crefname{remark}{Remark}{Remarks}
\crefname{example}{Example}{Examples}
\crefname{definition}{Definition}{Definitions}
\crefname{problem}{Problem}{Problems}
\crefname{claim}{Claim}{Claims}
\crefname{observation}{Observation}{Observation}
\crefname{construction}{Construction}{Construction}

\crefname{appendix}{Appendix}{Appendices}
\Crefname{appendix}{Appendix}{Appendices}
\AddToHook{cmd/appendix/after}{\crefalias{section}{appendix}}

\DeclareMathOperator{\Ortho}{O}

\DeclareMathOperator{\GL}{GL}

\DeclareMathOperator{\Span}{span}

\DeclareMathOperator{\tr}{tr}

\DeclareMathOperator{\id}{id}

\DeclareMathOperator{\vol}{vol}
\DeclareMathOperator{\Int}{int}

\newcommand{\shortStyle}{\textit}
\newcommand{\ie}{\shortStyle{i.e.,}}

\makeatletter
\renewcommand*{\eqref}[1]{%
  \hyperref[{#1}]{\textup{\tagform@{\ref*{#1}}}}%
}
\makeatother

\numberwithin{equation}{section}

\makeatletter
\newcommand{\fnsymb}[1]{\@fnsymbol{#1}}
\makeatother

\newcommand{\nQ}{n^{\smash{Q}}}
\newcommand{\hQ}{h^{\smash{Q}}}

\begin{document}

	
\expandafter\title
{A short polyhedral proof of Stoker's conjecture}
		
\author[S.\ J.\ Gortler]{Steven J.\ Gortler$^\fnsymb1$}
\address{$^\fnsymb1$Harvard University, 150 Western Ave, Allston MA, USA}
\email{sjg@cs.harvard.edu}

\author[L.\ Theran]{Louis Theran$^\fnsymb2$}
\address{$^\fnsymb2$University of St Andrews, St Andrews KY16 9SS, United Kingdom}
\email{louis.theran@st-andrews.ac.uk}

\author[M.\ Winter]{Martin Winter$^\fnsymb3$}
\address{$^\fnsymb3$Max Planck Institute for Mathematics in the Sciences, Inselstraße 22, 04103 Leipzig, Germany}
\email{martin.winter@mis.mpg.de}

\date{\today}
	
		
\date{\today}
\begin{abstract}
Stoker’s conjecture asserts that two convex polytopes of the same combinatorial type and with the same dihedral angles are normally equivalent, that is, their normal vectors are the same up to an orthogonal transformation. We give a short polyhedral proof of the stronger statement in which equality of dihedral angles is replaced by a one-sided inequality. The proof is self-contained up to assuming spectral and geometric properties of the Izmestiev matrix.
\end{abstract}

\maketitle

\section{Introduction}

Given a convex polytope $P$ with nonempty interior and facets $F_1,...,F_n$, we say that $F_i$ and $F_j$ are \emph{adjacent} if they share a ridge (\ie\ a face of codimension two). 
We denote this by $i\sim j$.
By $n_i$ we denote~the~outward \textit{unit normal vector} of $F_i$.
The \emph{dihedral angle} between adjacent facets $F_i$ and $F_j$ is given by
$$\theta_{ij}(P) := \pi - \arccos\<n_i,n_j\>.$$
%

In 1968 James J.\ Stoker asked whether the dihedral angles of a polytope determine its face angles \cite{stoker1968geometrical}.\nls This became known as \emph{Stoker's conjecture}.
We work with the following inequality variant of the conjecture:

\begin{theorem}[Stoker's conjecture]
    \label{thm:Stoker}
    Let $P,Q\subset\RR^d$ be two combinatorially equivalent polytopes with normal vectors $n_i$ and $\nQ_i$ respectively. 
    Suppose that $\theta_{ij}(P)\le \theta_{ij}(Q)$ whenever $i\sim j$.
    Then $\nQ_i= T n_i$ for some orthogonal transformation $T\in\Ortho(\RR^d)$.
\end{theorem}

A first proof of Stoker's conjecture, valid in all dimensions, was given by Wang and Xie in 2022 \cite{wang2022gromov}, derived as a consequence of their solution to Gromov's flat-corner domination conjecture. 
A shorter proof by Yuchen Bi, using an analytic approach based on smooth approximations, appeared in 2026 \cite{bi2026dihedral}.

In this note we give the first purely polyhedral proof of Stoker's conjecture.
%
%
This proof grew out of the rigidity theory of coned polytope frameworks that was developed by the third author in \cite{winter2024rigidity} and subsequently streamlined by all authors together with Robert Connelly in \cite{winterEnergies}.
The proof in this earlier form was made available in \cite{adiprasito2026stokerblog}.
The present note aims at a more self-contained, yet still compact presentation of the proof.
The only significant external ingredients that need to be assumed are the spectral and geometric properties of the \textit{Izmestiev matrix} \cite{izmestiev2010colin}.
This hides primarily an application of Minkowski’s second inequality and Bol’s characterization of its equality case.
%
%
%
%
%
A short polyhedral proof of the \textit{infinitesimal Stoker conjecture}, based on similar techniques, was given in \cite{winter2026short}.



\section{Proof of \cref{thm:Stoker}}

Our proof combines an adaptation of the classical stress energy technique (\cref{sec:Lorentzian}) with a topological argument (\cref{sec:topological_argument}).
The first part adapts the stress argument from positive semidefinite to a Lorentzian energy provided by the \textit{Izmestiev matrix}.
The existence of the latter we assume as given.
The topological argument is most naturally presented using the notion of \textit{generalized barycentric coordinates}.
What connects the two parts is the close relation of the Izmestiev matrix with a particular system of such coordinates known as Wachspress coordinates.

\subsection{Setup}

\begin{figure}[h!]
    \centering
    \includegraphics[width=0.99\linewidth]{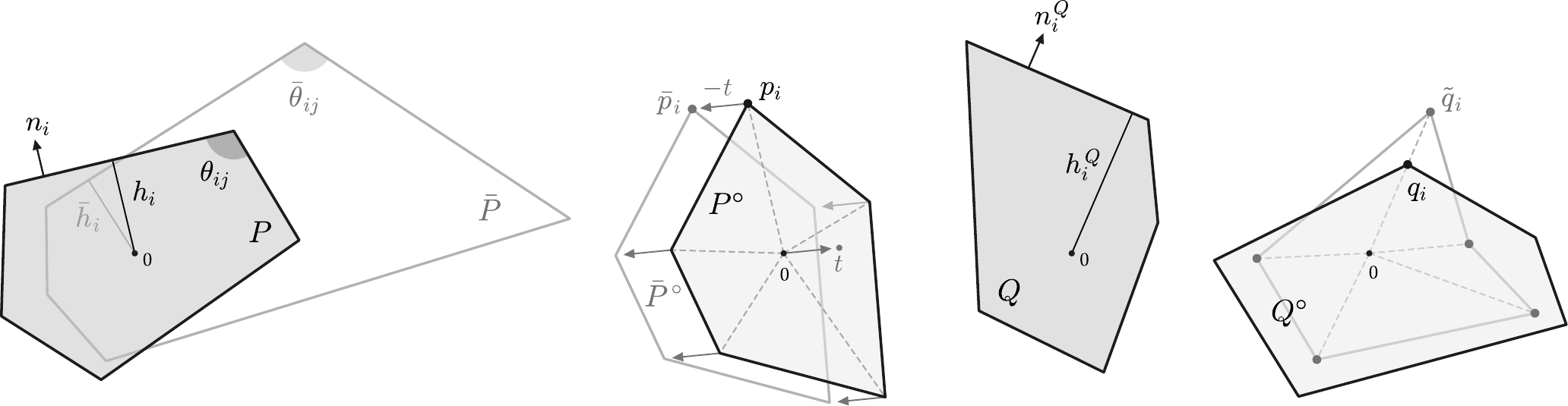}
    \caption{Visualization of the polytopes $P, \bar P, P^\circ, Q$ and $Q^\circ$, as well as of the point configurations $p_i,\bar p_i,q_i$ and $\tilde q_i$ used in the setup of the proof.}
    \label{fig:stoker_setup}
\end{figure}

%
Let $h_i$ and $\hQ_i$ be the heights of the $i$-th facet in $P$ and $Q$ over the origin, respectively.
We may assume that $0\in\Int(P)$ and $0\in\Int(Q)$, so that $h_i,\hQ_i>0$.
We define
$$p_i := \frac{n_i}{h_i},\qquad
\bar p_i=\bar p_i(t) := p_i - t,\qquad 
q_i := \frac{\nQ_i}{\raisebox{-0.8pt}{$\hQ_i$}},\qquad
\tilde q_i := \frac{\nQ_i}{h_i},
$$
as visualized in \cref{fig:stoker_setup}.
Observe that $p_i$ and $q_i$ are the vertices of the polar duals
\begin{align*}
    P^\circ &:= \{x \in \RR^d \mid \<x,y\>\le 1\text{ for all $y\in P$}\},
    \\
    Q^\circ &:= \{x \in \RR^d \mid \<x,y\>\le 1\text{ for all $y\in Q$}\}.
\end{align*}

The $\tilde q_i$ are not necessarily the vertices of any polytope. 
But the condition $\theta_{ij}(P)\le \theta_{ij}(Q)$ in \cref{thm:Stoker} is equivalent to $\<n_i,n_j\>\le \<\nQ_i,\nQ_j\>$, and hence
%
%
\begin{align}
     \<p_i,p_j\> &\le \<\tilde q_i,\tilde q_j\>,\qquad\text{whenever $i\sim j$}
    \label{eq:pq_le}
     \\
     \<p_i,p_j\> &= \<\tilde q_i,\tilde q_j\>,\qquad\text{whenever $i=j$}.
    \label{eq:pq_eq}
\end{align}
%
%

The points $\bar p_i$ are the vertices of the translate $P^\circ-t$, where $t$ is a free parameter that we determine later.
If $t\in \Int(P^\circ)$ then the origin is in the interior of $P^\circ-t$ (\cref{fig:stoker_setup}), and we can define $\bar P := (P^\circ-t)^\circ$.\nls
Then~$\bar P^\circ = P^\circ-t$ has an \emph{Izmestiev matrix} $\bar M = \bar M(t)$, whose existence and properties are the major external input to the proof; see \cref{sec:Izmestiev} below.
%
%
%
%
%

We summarize the setup: $P$ and $Q$ are the main objects of study in \cref{thm:Stoker}; $\bar P^\circ$ will be used to~define the energy through the geometry of its polar dual $\bar P$; $p_i, \bar p_i$ and $\tilde q_i$ are used in the energy argument; the polar $Q^\circ$ and its vertices $q_i$ enter the topological argument.

\subsection{The Izmestiev matrix}
\label{sec:Izmestiev}

The Izmestiev matrix is a special real-valued matrix associated to a convex polytope that was first constructed by Ivan Izmestiev \cite{izmestiev2010colin}. It is a volume Hessian, and up to a sign, a Colin de Verdière matrix of the polytope's edge graph.
Below we collect its relevant properties together with some immediate consequences (see \cite{izmestiev2010colin} or \cite[Theorem 3.3, Remark 3.7]{winter2024rigidity}).

Throughout we use boldface for variables whose components are indexed by the facets of $P$, for example, $\bs p=(p_1,...,p_n)\T\!\in\RR^{n\x d}$ (analogously $\barbs p$, $\bs q$ and $\tilbs q$), or $\bs 1= (1,...,1)\T\!\in\RR^n$.
\begin{itemize}[topsep=1ex, itemsep=1ex]
    \item[(M1)]
    $\bar M$ is symmetric.
    In particular, it defines a quadratic form $\bar E$ (the \textit{Izmestiev energy}): for $\bs w\in\RR^{n\x k}$ (where usually $k\in\{1,d\}$) we define
    %
    $$
    \bar E(\bs w)
    := \tr(\bs w\T\!\bar M\bs w)
    = \sum_{i,j} \bar M_{ij} \<w_i,w_j\>.
    $$
    \vspace{-2em}
    
    \item[(M2)] 
    $\displaystyle \bar M_{ij}\begin{cases} > 0 & \text{whenever $i\sim j$} \\ =0 & \text{whenever $i\not\sim j$ and $i\ne j$}\end{cases}.$
    %
    \\[1ex]
    In particular, in the definition of 
    $\bar E$ we only sum over adjacent pairs $i\sim j$ and the diagonal $i=j$. 
    Equations \eqref{eq:pq_le} and \eqref{eq:pq_eq} therefore give $\bar E(\bs p)\le \bar E(\tilbs q)$.
    
    \item[(M3)] $\ker \bar M = \Span\barbs p$. From this follows $\bar E(\barbs p + \bs w) = \bar E(\bs w)$ for all $\bs w\in\RR^{n\x d}$. 
    
    \item[(M4)] $\bar M$ is Lorentzian, \ie\ its signature has exactly one positive entry.

\end{itemize}
The entries of the Izmestiev matrix can be written down explicitly. 
We write $\bar F_i\subset \bar P$ for the $i$-th facet, and $\bar V_i$ and $\bar h_i$ for its volume and height. Let $\bar \theta_{ij}$ and $\bar V_{ij}$ be the dihedral angle and volume of the ridge $\bar F_i\cap \bar F_j$, whenever $i\sim j$.
The Izmestiev matrix itself is defined only up to a positive factor, and here we choose to normalize by the factor $C = C(t) := d(d-1)\vol(\bar P)$:
$$\bar M_{ij} 
:=
\frac{\bar V_{ij} \bar h_i \bar h_j}{C\sin(\bar\theta_{ij})}\quad\text{whenever $i\sim j$},\qquad 
\bar M_{ii} 
= 
\frac{\bar h_i^2}{C} \smash{\sum_{\mathclap{j:j\sim i}}} \bar V_{ij}\cot(\bar\theta_{ij}).
$$
%
%
%
An elementary computation gives
\begin{itemize}[topsep=1ex, itemsep=1ex]

    \item[(M5)] $\displaystyle \bs 1\T\!\bar M\bs w = \frac{1}{d\vol(\bar P)}\sum_i \bar V_i \bar h_i w_i$ for all $\bs w\in\RR^{n\x d}$
    
    \item[(M6)] $\bar E(\bs 1)
    = 1$ (see also the proof of \cref{res:alpha_GBCs} $(**)$). 
    More generally, the following holds: if $t\in\RR^d$ and $\bs t=(t,...,t)\T$ then $\bar E(\bs t) = \|t\|^2\ge0$.
    
\end{itemize}
The normalization furthermore permits
\begin{itemize}[topsep=1ex, itemsep=1ex]
    \item[(M7)] $\bar M(t)$ extends continuously to $t\in\partial P^\circ$. 
\end{itemize}

\subsection{The Lorentzian energy argument}
\label{sec:Lorentzian}

The classical stress energy argument requires a semidefinite energy \cite{Connelly1982}. 
From this point of view, $\bar M$ being ``merely'' Lorentzian is a serious obstacle.
We now describe~the ``Lorentzian trick'' for working around this. 

By (M6) we know that the vector $\bs 1$ lies in the positive cone of $\bar E$. Hence, $\bar M$ is negative semidefinite on its $\bar M$-orthogonal complement $\smash{\bs 1^{\bar M\bot}:=\{\bs x\in\RR^n\mid \bs 1\T\!\bar M \bs x=0\}}$.%
\footnote{If $\bs w\in\bs 1^{\bar M\bot}$, but also $\bar E(\bs w)>0$, then for $\alpha,\beta\in \RR$ (not both zero) we get $\bar E(\alpha \bs 1+\beta \bs w) = \alpha^2 \bar E(\bs 1) + 2\alpha\beta (\bs 1\T\!\bar M \bs w) + \beta^2 \bar E(\bs w) >0$. 
This yields a 2-dimensional space of positive signature, contradicting that $\bar M$ is Lorentzian.}
So, ideally, we work entirely within $\smash{\bs 1^{\bar M\bot}}$\!.
That this is possible requires the topological argument: in \cref{sec:topological_argument} we show that one can choose $t\in\Int(P^\circ)$ with $\smash{\bs 1\T\!\bar M(t)\tilbs q=0}$.
Presupposing this, we get $\bar E(\tilbs q)\le 0$ and the following chain of (in)equalities:
\begin{align*}
    0
    \le \|t\|^2 
    &\overset{\text{(M6)}}=\bar E(\bs t)
    \overset{\text{(M3)}}= \bar E(\barbs p + \bs t) 
    \,\overset{\text{def}}=\, \bar E(\bs p) 
    \!\overset{\text{(M2)}}\le\! \bar E(\tilbs q) 
    \le
    0.
\end{align*}
So the entire chain collapses to zero.
We consider the consequences of each collapsed inequality:
\begin{enumerate}
    \setlength{\itemsep}{1ex}
    
    \item 
    $0=\|t\|^2$.
    This gives $t=0$ and $\barbs p=\bs p$.
    
    \item 
    $\bar E(\bs p)=\bar E(\tilbs q)$.
    Using (M2), \eqref{eq:pq_le} and \eqref{eq:pq_eq} we get
    %
    $$
    0 = \bar E(\bs p)-\bar E(\tilbs q) 
    = \sum_{i\sim j} \underbrace{\bar M_{ij}}_{>0} \underbrace{(\<p_i,p_j\> - \<\tilde q_i,\tilde q_j\>)}_{\le 0}
    $$
    and so necessarily $\<p_i,p_j\>=\<\tilde q_i,\tilde q_j\>$ whenever $i\sim j$ (or $i=j$).


    \item 
    $\bar E(\tilbs q)=0$. 
    Since $\bar M$ is semidefinite on $\bs 1^{\bar M\bot}\supseteq \Span(\tilbs q)$, vanishing energy implies
    $$
    \Span(\tilbs q)
    \subseteq 
        \ker \bar M 
    \,\overset{\text{(M3)}}=\, \Span(\barbs p) \overset{\text{(1)}}=\Span(\bs p).
    $$
    Equivalently, $\tilbs q = T\bs p$ for some linear transformation $T$.\footnote{We write $T\bs p$ to denote the configuration obtained by applying $T$ to all $p_i$ simultaneously.}
    
\end{enumerate}
Unfolding $\tilbs q$ and $\bs p$ in (2) and (3) yields $\<n_i,n_j\>=\<\nQ_i,\nQ_j\>$ for $i\sim j$ and $i=j$, as well as $\bs n^{\smash{Q}} = T\bs n$.

It remains to show that $T$ is orthogonal: for $A:=T\T T-I$ holds
$$
n_i\T \!A n_j=0
\qquad\text{whenever }i\sim j\text{ or }i=j.
$$
For fixed $i$, the vectors $\{n_j \mid j\sim i \text{ or } i=j\}$ span $\mathbb R^d$.
Hence $An_i=0$ for every $i$. Since the facet normals also span $\mathbb R^d$, we conclude $A=0$, so $T$ is orthogonal.
This finishes the proof of \cref{thm:Stoker}.

\subsection{The topological argument}
\label{sec:topological_argument}

It remains to show the following:

\begin{proposition}
    \label{res:topological}
    There exists $t\in\Int(P^\circ)$ with $\bs 1\T\! \bar M(t)\tilbs q=0$.
\end{proposition}

\begin{proof}

Define the map $\phi_{\tilbs q}\: \Int(P^\circ)\to\RR^d$ as follows:
$$\phi_{\tilbs q}(t) := 
        \bs 1\T\!\bar M(t)\tilbs q
        =
        \sum_i \alpha_i(t)\tilde q_i,
        \qquad\text{where }
        \alpha_i(t) := (\bs 1\T\! \bar M(t))_i 
        \overset{\text{\normalfont(M5)}}=
        \frac{\bar V_i(t)\bar h_i(t)}{d\vol(\bar P(t))}
        .
$$
%
%
We need to show that $0$ lies in the image of $\Int(P^\circ)$ under $\phi_{\tilbs q}$.
%
%
%
%
%
By (M7) the $\alpha_i(t)$ extend continuously to~$t\in$ $\partial P^\circ$, and hence $\phi_{\tilbs q}$ induces a map $P^\circ\to\RR^d$.
By the existence property of the Brouwer degree, it therefore suffices to show that the image of $\partial P^\circ$ under $\phi_{\tilbs q}$ has non-zero degree around the origin in $\RR^d$.
%
%
Consider the linear homotopy
$$\phi_s := (1-s)\phi_{\tilbs q} + s \phi_{\bs q},\quad s\in[0,1],\qquad \text{where } \phi_{\bs q}(t) := \sum_i \alpha_i(t) q_i.$$
%
Since the degree around zero is preserved by homotopies in $\RR^d\setminus\{0\}$, it suffices to verify
\pagebreak
\begin{myenumerate}
    \item $\phi_s|_{\partial P^\circ}$ is a homotopy in $\RR^d\setminus\{0\}$. 
    \item the image of $\partial P^\circ$ under $\phi_{\bs q}$ has non-zero degree around the origin.
\end{myenumerate}
These claims follow from \cref{res:phi_nonerzo,res:phi_nonerzo_degree} below.    
\end{proof}
%
Both claims are most naturally proven using the notion of \emph{generalized barycentric coordinates} (GBCs). 
A family of continuous maps $\beta_i\:P^\circ\to\RR$ is called a system of GBCs if for all $t\in P^\circ$ holds
$$(*)\;\,\beta_i(t)\ge 0,\qquad (**)\;\,\sum_i \beta_i(t)=1, \qquad (*{*}*)\;\,\sum_i\beta_i(t) p_i=t.$$
In other words, $(*{*}*)$ expresses $t$ as a convex combination of the vertices of $P^\circ$.
For example, the classical~ba\-rycentric coordinates are the unique such system on a simplex.
Every polytope other than a simplex~admits infinitely many different GBCs.
In particular, the following:

\begin{lemma}
    \label{res:alpha_GBCs}
The $\alpha_i$ form a system of GBCs on $P^\circ$.
\end{lemma}

These are known as the \emph{Wachspress coordinates} of $P^\circ$.
Note that the $\alpha_i$ depend only on $P^\circ$, and not the rest of the setup.
In particular, they can be defined for other polytopes as well, such as $Q^\circ$.

\begin{proof}[Proof of \cref{res:alpha_GBCs}]

    By (M7), it suffices to verify the defining properties in the interior of \(P^\circ\).
    
    Proof of $(*)$: this is clear from volumes and heights being positive.

    Proof of $(**)$: observe that $\tfrac1d \bar V_i\bar h_i$ is the volume of the cone $C_i\subset \bar P$ with base at the facet $\bar F_i$ and apex at the origin. These cones have pairwise disjoint interiors and cover all of $\bar P$.
    Thus, the claim follows from
    $$\sum_i \tfrac1d \bar V_i \bar h_i = \vol(\bar P).$$

    Proof of $(*{*}*)$: Recall that Minkowski's balancing condition states $\sum_i \bar V_i\bar n_i=0$, where the $\bar n_i$ are the outward unit normal vectors of $\bar P$. This gives 
    $$\sum_i \alpha_i(t) \bar p_i 
    = \frac1{d\vol(\bar P)}\sum_i \bar V_i \bar h_i \frac{\bar n_i }{\bar h_i} 
    = \frac1{d\vol(\bar P)} \sum_i \bar V_i \bar n_i 
    = 0.$$
    Substituting $p_i = \bar p_i + t$ and using $(**)$ yields the claim.
\end{proof}

The following property (P) is a direct consequence of the definition of a face, and holds for general GBCs:%
    \footnote{A convex subset $f\subseteq P$ is an (extreme) face of $P$ if for points $p_1,...,p_n\in P$ and positive convex coefficients $\lambda_1,...,\lambda_n>0$ with $\lambda_1 p_1+\cdots+\lambda_n p_n\in f$ holds $p_1,...,p_n\in f$.}
if $t\in f$ for some face $f\subseteq P^\circ$, then $\alpha_i(t)> 0$ only for $p_i\in f$.
With these preparations we can prove \itm1 and \itm2 in the proof of \cref{res:topological}.

\begin{lemma}
    \label{res:phi_nonerzo}
    $\phi_s(t)\ne 0$ for all $s\in[0,1]$ and $t\in\partial P^\circ$.
\end{lemma}
\begin{proof}
    Let $f\subset \partial P^\circ$ be some face with $t\in f$, and let $f^Q\subset\partial Q^\circ$ be the corresponding face of $Q^\circ$.
    Since~$f^Q$~is a proper face, there exists $c\in\RR^d$ so that $\<c,q_i\> > 0$~for all $q_i\in f^Q$ (for example, let $c$ be the normal vector of a hyperplane that supports $Q^\circ$ at $f^Q$).
    Using property (P), this implies $\<c,\phi_{\bs q}(t)\>>0$.
    Likewise, since all heights are positive, we also have
    \[\<c,\tilde q_i\> = \frac{\hQ_i}{h_i}\<c,q_i\> > 0 
    \;\implies\; 
    \<c,\phi_{\tilbs q}(t)\>>0
    \;\implies\; 
    \<c,\phi_s(t)\>>0.\qedhere\]
\end{proof}

\begin{lemma}
    \label{res:phi_nonerzo_degree}
    The image of $\partial P^\circ$ under $\phi_{\bs q}$ has non-zero degree around $0$.
\end{lemma}
\begin{proof}
    Property (P) for the $\alpha_i$ gives us the following: if $f\subseteq P^\circ$ and $f^Q\subseteq Q^\circ$ are corresponding faces, then $\phi_{\bs q}(f)\subseteq f^Q$. In particular, $\phi_{\bs q}$ induces a map $\partial P^\circ\to\partial Q^\circ$.
    
    Now choose some system of GBCs $\beta_i\:Q^\circ\to\RR$ on $Q^\circ$ and consider the analogous map
    $$\psi_{\bs p}\:\partial Q^\circ \to \partial P^\circ,\qquad t\mapsto \sum_i \beta_i(t) p_i.$$
    Here property (P) implies $\psi_{\bs p}(f^Q)\subseteq f$.
    
    Set $\rho :=\phi_{\bs q} \circ \psi_{\bs p}$, which is a map $\partial Q^\circ \to \partial Q^\circ$.
    Moreover, $\rho(f^Q)\subseteq f^Q$.
    Since faces are closed under convex combination, the linear homotopy from $\rho$ to $\id\:\partial Q^\circ\to\partial Q^\circ$ never intersects the origin.
    In particular, it is a homotopy in $\RR^d\setminus\{0\}$.
    Since $0\in\Int(Q^\circ)$, the identity $\partial Q^\circ\to\partial Q^\circ$ has non-zero degree around $0$.
    Therefore, the same is true for $\rho$ and, since the Brouwer degree is multiplicative under composition, also for $\phi_{\bs q}$.
\end{proof}

{
\small 

\subsection*{Acknowledgments.}

Martin Winter thanks Arseniy Akopyan, who brought to their attention that Winter's 2023 paper \cite{winter2024rigidity} essentially contains a proof of Stoker's conjecture, which triggered this development. 

\subsection*{Funding}
Martin Winter is funded by the SPP 2458 ``Combinatorial Synergies'' (project ID 539851419), funded by the Deutsche Forschungsgemeinschaft (DFG, German Research Foundation).

\subsection*{Statement on AI use}
In September 2026, Arseniy Akopyan, in conversation with ChatGPT, recognized that the results of Martin Winter’s 2023 article \cite{winter2024rigidity} yield a proof of Stoker’s conjecture. Martin Winter extracted the essential argument from \cite[Lemma 4.3]{winter2024rigidity} and made it available through \cite{adiprasito2026stokerblog}. The present proof is a distillation of that argument, incorporating improvements from \cite{winterEnergies}. ChatGPT was used for proofreading, literature searches, and critical review of the manuscript. The authors take full responsibility for the content and correctness of this article.



}


\bibliographystyle{abbrv}
\bibliography{literature}



\end{document}